\documentclass[10pt,reqno]{amsart}
\usepackage[T1]{fontenc}
\usepackage{lmodern}
\usepackage{amsmath,amssymb,amsthm,booktabs,array}
\usepackage{enumitem}
\usepackage{xcolor}
\usepackage[a4paper,left=0.85in,right=0.85in,top=0.75in,bottom=0.75in]{geometry}
\definecolor{eqrefred}{RGB}{255,0,0}
\definecolor{refblue}{RGB}{0,0,255}
\usepackage[
    colorlinks=true,
    linkcolor=eqrefred,
    citecolor=refblue,
    urlcolor=refblue
]{hyperref}

\let\originaleqref\eqref
\renewcommand{\eqref}[1]{%
  \textcolor{eqrefred}{\originaleqref{#1}}%
}
\allowdisplaybreaks[2]
\numberwithin{equation}{section}
\newtheorem{theorem}{Theorem}[section]
\newtheorem{lemma}[theorem]{Lemma}
\newtheorem{proposition}[theorem]{Proposition}

\theoremstyle{remark}
\newtheorem{remark}[theorem]{Remark}
\newcommand{\R}{\mathbb{R}}
\newcommand{\C}{\mathbb{C}}
\newcommand{\dd}{\,\mathrm{d}}
\DeclareMathOperator{\Rea}{Re}
\DeclareMathOperator{\Ima}{Im}
\DeclareMathOperator{\diag}{diag}
\DeclareMathOperator{\ind}{ind}
\DeclareMathOperator{\Span}{span}
\title[Nondegeneracy of the degree-two vortex]
{\small Nondegeneracy of the degree-two magnetic Ginzburg--Landau vortex}
\author{Song Wang}
\address{Department of Mathematics, The Chinese University of Hong Kong, Shatin, NT, Hong Kong}
\email{songw@link.cuhk.edu.hk}
\author{Juncheng Wei}
\address{Department of Mathematics, The Chinese University of Hong Kong, Shatin, NT, Hong Kong}
\email{wei@math.cuhk.edu.hk}
\author{Zikai Ye}
\address{Department of Mathematics, Uppsala University, 751 06 Uppsala, Sweden}
\email{zikai.ye@math.uu.se}

\subjclass[2020]{Primary 35Q56; Secondary 35J50, 35P15}
\keywords{Magnetic Ginzburg--Landau vortices, nondegeneracy, Morse index, Yang--Mills--Higgs equations}

\hypersetup{
    pdftitle={Nondegeneracy of the degree-two magnetic Ginzburg-Landau vortex},
    pdfauthor={Song Wang, Juncheng Wei, Zikai Ye}
}

\usepackage{microtype}
\usepackage{etoolbox}
\makeatletter
\apptocmd{\normalsize}{%
  \setlength{\abovedisplayskip}{4pt plus 1pt minus 1pt}%
  \setlength{\belowdisplayskip}{4pt plus 1pt minus 1pt}%
  \setlength{\abovedisplayshortskip}{1pt plus 1pt}%
  \setlength{\belowdisplayshortskip}{2pt plus 1pt minus 1pt}%
  \setlength{\jot}{2pt}%
}{}{}
\makeatother
\setlist{nosep}
\makeatletter
\patchcmd{\@maketitle}{\global\topskip42\p@}{\global\topskip24\p@}{}{}
\patchcmd{\@maketitle}{\dimen@34\p@}{\dimen@20\p@}{}{}
\patchcmd{\@setauthors}{\@topsep30\p@}{\@topsep20\p@}{}{}
\patchcmd{\@setabstracta}{\skip@20\p@}{\skip@14\p@}{}{}
\makeatother
\begin{document}

\begin{abstract}
In this paper, we prove that the standard degree-two magnetic Ginzburg-Landau vortex is nondegenerate and has Morse index two for $\lambda>1$. Together with the results of Gustafson-Sigal \cite{GS}, this determines its Morse index and the kernel of the gauge-fixed linearized operator for all $\lambda>0$. The key ingredient of the proof is a reduction of the quadratic form of the gauge-fixed linearized operator to a scalar quadratic form.
\end{abstract}

\maketitle

\section{Introduction}\label{sec:introduction}

The magnetic Ginzburg-Landau model was introduced in the theory of superconductivity \cite{GL,Abrikosov} and also describes the static $U(1)$ Yang-Mills-Higgs model \cite{NO,JT}. In $\R^2$, the energy functional is given by
\begin{equation}\label{eq:energy}
E_\lambda(\psi,A)=\frac12\int_{\R^2} \left( |\nabla_A\psi|^2+|dA|^2 +\frac{\lambda}{4}(1-|\psi|^2)^2 \right)\dd x,
\end{equation}
where $\psi:\R^2\to\C$, the Higgs field, is a complex-valued function, $A$, the magnetic vector potential, is a real-valued one-form, $\nabla_A=d-iA$ is the covariant derivative and $\lambda>0$ is the coupling constant.

The cases $\lambda<1$ and $\lambda>1$ are called Type-I and Type-II respectively. The case $\lambda=1$ is called the self-dual case.

The corresponding Euler-Lagrange equations of $E_\lambda$ are
\begin{equation}\label{eq:EL}
 \begin{cases}
 \Delta_A\psi+\dfrac{\lambda}{2}(|\psi|^2-1)\psi=0,\\[2pt]
 d^*dA=\Ima(\bar\psi\nabla_A\psi),
 \end{cases}
\end{equation}
where $\Delta_A:=\nabla_A^*\nabla_A$ is the connection Laplacian and $d^*=-*d*$ is the codifferential, where $*$ is the Hodge star operator. Furthermore, the energy is invariant under translations and gauge transformations
$(\psi,A)\longmapsto(e^{i\gamma}\psi,A+d\gamma)$
for any smooth real-valued function $\gamma$.

Nielsen-Olesen \cite{NO} studied rotationally symmetric vortex solutions of degree $n$ with $|n|\geq 1$. In polar coordinates $(r,\theta)$, the standard $n$-vortex takes the form
\begin{equation}\label{eq:vortex}
(\psi^{(n)},A^{(n)}) =\left(U_n(r)e^{in\theta},nV_n(r)\,d\theta\right),
\end{equation}
for some $U_n$ and $V_n$ satisfying $U_n(0)=V_n(0)=0$ and $U_n(\infty)=V_n(\infty)=1$. The Higgs field $\psi^{(n)}$ has a zero of multiplicity $|n|$. Without loss of generality, we assume $n\geq1$ in the rest of the paper.

The existence of positive solutions $U_n,V_n$ for every $\lambda>0$ was established by Berger-Chen \cite{BC}. Uniqueness was proved in certain ranges of $\lambda$ by Clemons \cite{Clemons} and Alama-Bronsard-Giorgi \cite{ABGi}. Recently, Murakami \cite{Murakami} proved uniqueness for all $\lambda>0$.

When $\lambda=1$, Bogomolny \cite{Bogomolny} showed that the energy minimization problem reduces to the first-order system
\begin{equation*}
\begin{cases}
(\nabla_{A,1}+i\nabla_{A,2})\psi=0,\\
*dA=\dfrac{1-|\psi|^2}{2}.
\end{cases}
\end{equation*}

Weinberg \cite{Weinberg} established the existence of $2n$ linearly independent real zero modes up to gauge transformations for vortices of degree $n$. Taubes \cite{Taubes} subsequently proved that up to a gauge transformation, the solutions are uniquely determined by the zeros of $\psi$, counted with multiplicity. Thus, the moduli space of degree-$n$ vortices is
$\mathcal{M}_n\simeq\operatorname{Sym}^n(\C)\simeq\C^n.$

Moreover, when $\lambda=1$, the kernel of the linearized operator up to gauge transformations coincides with the tangent space of $\mathcal{M}_n$ \cite{Stuart,GS}. For any $\lambda>0$, the kernel of the gauge-fixed linearized operator contains two $L^2$ translational modes
\begin{equation*}
T_j^{(n)}=(\partial_j\psi^{(n)}-iA_j^{(n)}\psi^{(n)},\partial_jA^{(n)}-dA_j^{(n)})\quad\text{for }j=1,2.
\end{equation*}

When $\lambda=1$, for $k=2,\dots,n$, let $(\psi_{k,w}^{(n)},A_{k,w}^{(n)})$ be the family of solutions whose zeros are the roots of $\zeta^n-w\zeta^{n-k}$, where $w=w_1+iw_2\in\C$ and $(\psi_{k,0}^{(n)},A_{k,0}^{(n)})=(\psi^{(n)},A^{(n)})$. For a suitable choice of gauge, the other $2(n-1)$ linearly independent elements of the kernel of the gauge-fixed linearized operator are
\begin{equation*}
Z_{k,j}^{(n)}=\left.\left(\frac{\partial\psi_{k,w}^{(n)}}{\partial w_j},\frac{\partial A_{k,w}^{(n)}}{\partial w_j}\right)\right|_{w=0}\quad\text{for }j=1,2.
\end{equation*}
Since a rotation by $\theta$ sends $w$ to $e^{ik\theta}w$, $Z_{k,1}^{(n)}$ and $Z_{k,2}^{(n)}$ correspond to the Fourier modes $|m|=k$.

For $\lambda\neq 1$, the stability of the standard vortices was a longstanding question posed by Jaffe-Taubes \cite{JT}. Almeida-Bethuel-Guo \cite{ABG} established the instability of higher-degree vortices for sufficiently large $\lambda$. Gustafson-Sigal \cite{GS} proved the following results.
\begin{itemize}
 \item For $n=1$, the standard vortex is stable for every $\lambda>0$.
 \item For $n\geq2$, the standard vortex is stable for $0<\lambda<1$ and unstable for $\lambda>1$.
\end{itemize}

In the stable cases, their results also imply nondegeneracy of the corresponding $n$-vortices. For $n\geq2$ and $\lambda>1$, their argument gives a negative direction in each Fourier mode $m=2,\dots,n$. More recently, Alonso-Izquierdo, Migu\'elez-Caballero and Queiruga \cite{AMQ} investigated the spectral structure of higher-degree vortices numerically. However, a rigorous
determination of the exact Morse index and nondegeneracy were left open.

For the non-magnetic Ginzburg-Landau equation
\begin{equation*}
-\Delta u=(1-|u|^2)u\qquad\text{in }\R^2,
\end{equation*}
del Pino-Liu-Musso-Wei-Yang \cite{DPLMWY} recently proved the nondegeneracy of the standard vortices of degrees two and three up to phase rotations and translations. Their Morse indices are two and six, respectively.

For the self-dual Yang-Mills-Higgs model on a closed oriented Riemannian manifold, Pigati-Stern \cite{PS} showed that under a uniform bound on the rescaled energies, the normalized energy measures of critical points converge along a subsequence to the weight measure of a stationary integral varifold of codimension two as the rescaling parameter tends to zero. Using the standard $1$-vortex as the normal profile, Badran-del Pino \cite{BdP} and Liu-Ma-Wei-Wu \cite{LMWW} constructed entire solutions in $\R^4$ concentrating near minimal surfaces. Both constructions use the nondegeneracy of the $1$-vortex. The stability and nondegeneracy of the solutions in \cite{LMWW} were further established by Liu-Wei-Ye \cite{LWY}.

In this paper, we consider the Type-II case $\lambda>1$. For notational simplicity, we write $(\psi,A)=(\psi^{(2)},A^{(2)})$, $U=U_2$ and $V=V_2$. Let $\mathcal{L}$ be the linearized operator of \eqref{eq:EL} at $(\psi,A)$. After gauge fixing (see Section~\ref{sec:modes}), the linearized operator is given by
\begin{equation}\label{eq:gauge-def}
\mathbb{L}=\mathcal{L}+\Theta\Theta^*,
\end{equation}
where $\Theta\gamma=(i\gamma\psi,d\gamma)$ and $\Theta^*(\xi,C)=\Ima(\bar\psi\xi)+d^*C$ is the real $L^2$ adjoint of $\Theta$. Throughout the paper, the kernels of the linearized operators are taken in $L^2$.

The $L^2$ translational modes
\begin{equation*}
T_j=(\partial_j\psi-iA_j\psi,\partial_jA-dA_j)\quad\text{for }j=1,2,
\end{equation*}
satisfy $\Theta^*T_j=0$ and $\mathbb{L} T_j=0$.

The main result of this paper is the following theorem.
\begin{theorem}\label{thm:main}
For every $\lambda>1$, the standard $2$-vortex $(\psi,A)$ is nondegenerate, i.e., every bounded solution of $\mathbb{L}(\xi,C)=0$ is a real linear combination of $T_1$ and $T_2$. Furthermore, $\mathbb{L}$ has Morse index two.
\end{theorem}

\begin{remark}
As shown in Section~\ref{sec:gauge-fixing}, the space of bounded solutions of $\mathbb{L}(\xi,C)=0$ coincides with the $L^2$ kernel of $\mathbb{L}$.
\end{remark}

Together with the results of Gustafson-Sigal \cite{GS} for $0<\lambda\leq1$, Theorem~\ref{thm:main} determines the Morse index and the kernel of the gauge-fixed linearized operator for the standard $2$-vortex for all $\lambda>0$. In particular, for each fixed $\lambda>1$, $\mathbb{L}$ is invertible on the $L^2$ orthogonal complement of $\Span_{\R}\{T_1,T_2\}$.

\subsection*{Further questions}

\begin{enumerate}[label=(\arabic*),leftmargin=*,nosep]

\item \textbf{Higher-degree vortices.}
For $n\geq3$ and $\lambda>1$, are the standard vortices nondegenerate? The instability argument of Gustafson-Sigal \cite[\S7]{GS} gives $\ind_{\R}\mathbb{L}^{(n)}\geq2(n-1)$. Is this lower bound sharp? For $n=3$, the angular comparison in \cite{GS} reduces the problem to the modes $m=2,3,4$.

\item \textbf{Higher-dimensional solutions.}
The degree-one vortices used in \cite{LMWW,BdP} are stable and nondegenerate \cite{GS}. Can similar constructions be carried out using a nondegenerate normal profile of finite positive Morse index?

\end{enumerate}

\subsection*{Idea of the proof}
Following Gustafson-Sigal \cite{GS}, we use the Fourier decomposition $\mathbb{L}_{\C}\simeq\bigoplus_{m\in\mathbb{Z}}\mathbb{L}_m$ (see Section~\ref{sec:modes}). By symmetry, it suffices to consider $m\geq0$. The operators $\mathbb{L}_0$ and $\mathbb{L}_m$ for $m\geq3$ are positive, while $\mathbb{L}_1$ is nonnegative with a simple translational zero mode. Since $\ind_{\C}\mathbb{L}_2\geq1$ by \cite{GS}, it suffices to prove
\begin{equation}\label{eq:upper-intro}
\ind_{\C}\mathbb{L}_2+\dim_{\C}\ker\mathbb{L}_2\leq1.
\end{equation}

In Section~\ref{sec:proof}, we reduce \eqref{eq:upper-intro} to the positivity of a scalar quadratic form $\mathfrak{q}[h]$ under the trace condition
\begin{equation}\label{eq:trace-condition}
h(r_c)=0,
\end{equation}
where $r_c=\sqrt{\frac{8}{\lambda+1}}$. On $(0,r_c)$, we write $\mathfrak{q}[h]$ in terms of $Uh$ to cancel the leading negative term of the potential. On $(r_c,\infty)$, the potential is nonnegative for $r\geq\sqrt{3}r_c$. By the estimates of $U,V$ and the Cauchy-Schwarz inequality, we prove positivity on both intervals. Hence the quadratic form of $\mathbb{L}_2$ is strictly positive on a subspace of complex codimension one. Together with the instability result of \cite{GS}, \eqref{eq:upper-intro} gives $\ind_{\C}\mathbb{L}_2=1$ and $\ker\mathbb{L}_2=\{0\}$. Theorem~\ref{thm:main} then follows from the other Fourier modes.

\section{Preliminaries}\label{sec:modes}

Throughout this section, $n=2$ and $\lambda>1$. We recall some results of Gustafson-Sigal \cite{GS}.

\subsection{Standard 2-vortex}
For $(\psi,A)=(Ue^{2i\theta},2V\,d\theta)$, we have
$\nabla_A\psi=e^{2i\theta}(U'\,dr+2i(1-V)U\,d\theta).$
The equations \eqref{eq:EL} reduce to
\begin{equation}\label{eq:radial}
 \begin{cases}
 -U''-\dfrac{U'}r+\dfrac{4(1-V)^2}{r^2}U +\dfrac\lambda2(U^2-1)U=0,\\[2pt]
 V''-\dfrac{V'}r+U^2(1-V)=0.
 \end{cases}
\end{equation}

By \cite[Theorem~2 and Proposition~1]{GS}, $U$ and $V$ satisfy the following properties:
\begin{itemize}
    \item $0<U,V<1$ on $(0,+\infty)$.
    \item On $(0,+\infty)$, $V'>0$ and
    \begin{equation}\label{eq:profile-properties}
    0<U'<\frac{2(1-V)U}{r}.
    \end{equation}
    \item $U(r)=cr^2+O(r^4)$ and $V(r)=O(r^2)$ as $r\to 0$ for some constant $c>0$.
    \item $1-U,1-V=O(e^{-\delta r})$ as $r\to\infty$ for some constant $\delta>0$.
\end{itemize}
By \eqref{eq:radial} and the exponential decay of $1-U$ and $1-V$, the translational modes $T_j$ decay exponentially.

\subsection{Gauge fixing}\label{sec:gauge-fixing}
Consider the real Hilbert space $\mathcal{X}=L^2(\R^2;\C)\oplus L^2(\R^2;\R^2)$ equipped with the inner product
\begin{equation*}
\langle(\xi,C),(\eta,D)\rangle_{\mathcal{X}}:=\int_{\R^2}\bigl(\Rea(\bar\xi\eta)+C\cdot D\bigr)\dd x.
\end{equation*}
For $(\xi,C)\in H^1$, let
$Q[\xi,C]=D^2E_\lambda(\psi,A)[(\xi,C),(\xi,C)]$
be the second variation of $E_\lambda$ at $(\psi,A)$. The corresponding linearized operator is
\begin{equation*}
\mathcal{L}\binom{\xi}{C}=
\begin{pmatrix}
\Delta_A\xi-i\psi d^*C+2iC\cdot\nabla_A\psi+\frac{\lambda}{2}((2U^2-1)\xi+\psi^2\bar\xi)\\
d^*dC+U^2C+\Ima(\overline{\nabla_A\psi}\,\xi+\overline{\nabla_A\xi}\,\psi)
\end{pmatrix}.
\end{equation*}

By gauge invariance, we have $\mathcal{L}\Theta\gamma=0$ for any $\gamma\in C_c^\infty(\R^2;\R)$. By translation and gauge invariance, the translational modes
\begin{equation}\label{eq:translations}
T_j=(\partial_j\psi-iA_j\psi,\partial_jA-dA_j)\quad\text{for }j=1,2,
\end{equation}
satisfy $\mathcal{L}T_j=0$. By \eqref{eq:EL}, we also have $\Theta^*T_j=0$.

To study the kernel of $\mathcal{L}$ up to gauge transformations, we consider $(\xi,C)$ orthogonal to $\Theta\gamma$ for any $\gamma\in C_c^\infty(\R^2;\R)$. By integrating by parts, we have
\begin{equation*}
0=\langle(\xi,C),\Theta\gamma\rangle_{\mathcal{X}}=\int_{\R^2}\gamma(\Ima(\bar\psi\xi)+d^*C)\dd x.
\end{equation*}
Hence the orthogonality condition is equivalent to the gauge condition
$\Theta^*(\xi,C)=\Ima(\bar\psi\xi)+d^*C=0.$

Thus, we consider the gauge-fixed operator $\mathbb{L}:=\mathcal{L}+\Theta\Theta^*$, which takes the form
\begin{equation*}
\mathbb{L}\binom{\xi}{C} =\binom{ \nabla_A^*\nabla_A\xi+\bigl((\lambda+\tfrac12)U^2-\tfrac\lambda2\bigr)\xi +\tfrac{\lambda-1}{2}\psi^2\bar\xi+2iC\cdot\nabla_A\psi }{ -\Delta C+U^2C+2\Ima(\overline{\nabla_A\psi}\,\xi) }.
\end{equation*}
and is a uniformly elliptic self-adjoint operator on $\mathcal{X}$ with domain $H^2$. It coincides with $\mathcal{L}$ on $\ker\Theta^*$ and $T_j\in\ker\mathbb{L}$ for $j=1,2$.

By a direct calculation, the associated quadratic form is given by
\begin{equation}\label{eq:fixed-form}
\begin{aligned}
\widetilde Q[\xi,C]:=Q[\xi,C]+\|\Theta^*(\xi,C)\|_2^2= &\int_{\R^2}\bigl\{|\nabla_A\xi|^2+|\nabla C|^2+U^2|C|^2+\tfrac\lambda2(U^2-1)|\xi|^2\\
&+\lambda[\Rea(\bar\psi\xi)]^2+[\Ima(\bar\psi\xi)]^2+4C\cdot\Ima(\overline{\nabla_A\psi}\,\xi)\bigr\}\dd x.
\end{aligned}
\end{equation}

To study the kernel and negative eigenvalues of $\mathcal{L}$ under the gauge condition, it suffices to consider $\mathbb{L}$ on $\mathcal{X}$. In fact, we have the following lemma.
\begin{lemma}\label{lem:gauge}
For every $\mu\leq0$, $\ker(\mathbb{L}-\mu) =\ker(\mathcal{L}-\mu)\cap\ker\Theta^*$.
\end{lemma}
\begin{proof}
Since $\Theta^*\Theta=-\Delta+U^2$ has trivial $L^2$ kernel and essential spectrum $[1,\infty)$, we have $\Theta^*\Theta>0$. Hence $\Theta:H^1\to\mathcal{X}$ has closed range and $\mathcal{X}=\ker\Theta^*\oplus\operatorname{Im}\Theta$. 

For $(\xi,C)\in H^1$, by solving $\Theta^*\Theta\gamma=\Theta^*(\xi,C)$, we have the orthogonal decomposition
$(\xi,C)=(\xi_\perp,C_\perp)+\Theta\gamma,$
where $\Theta^*(\xi_\perp,C_\perp)=0$ and $\gamma\in H^2$. 

By gauge invariance, we have $\mathcal{L}\Theta=0$ and hence
\begin{equation*}
\widetilde Q[\xi,C]=Q[\xi_\perp,C_\perp]+\|(-\Delta+U^2)\gamma\|_2^2.
\end{equation*}
Thus $\mathbb{L}$ is strictly positive on the gauge directions and coincides with $\mathcal{L}$ on $\ker\Theta^*$. In particular, if $\mathbb{L}(\xi,C)=\mu(\xi,C)$ with $\mu\leq0$, testing against $\Theta\gamma$ gives
$\|(-\Delta+U^2)\gamma\|_2^2 =\mu\|\Theta\gamma\|_2^2\leq0,$
which implies $\gamma=0$. This proves the assertion.
\end{proof}

Since $U\to1$ and $|\nabla_A\psi|\to0$ as $r\to\infty$, by \eqref{eq:fixed-form} we have
\begin{equation*}
\widetilde Q[\xi,C]\geq\int_{\R^2}\left(|\nabla_A\xi|^2+|\nabla C|^2+\frac12(|\xi|^2+|C|^2)\right)\dd x
\end{equation*}
for $(\xi,C)\in H^1$ supported in $\R^2\setminus B_{R_0}$ with $R_0$ sufficiently large. By this estimate and Rellich's theorem, the nonpositive spectrum of $\mathbb{L}$ consists of finitely many eigenvalues of finite multiplicity. We denote by $\ind_{\R}\mathbb{L}$ the number of negative eigenvalues counted with multiplicity. By Lemma~\ref{lem:gauge}, this is also the Morse index of $Q$ on $H^1\cap\ker\Theta^*$.

As in \cite{GS}, we say that the vortex is \emph{stable} if
$\widetilde Q[\xi,C]\geq c\|(\xi,C)\|_2^2$
for some constant $c>0$ and all $(\xi,C)\in H^1\cap\Span_{\R}\{T_1,T_2\}^{\perp}$. We say that the vortex is \emph{unstable} if $\ind_{\R}\mathbb{L}>0$.

By elliptic regularity, any $L^2$ solution of $\mathbb{L}(\xi,C)=0$ is bounded. Conversely, let $(\xi,C)$ be a bounded solution of $\mathbb{L}(\xi,C)=0$. For $R>2R_0$, take $\eta_R\in C_c^\infty(B_{2R}\setminus\overline{B}_{R_0})$ with $\eta_R=1$ on $B_R\setminus B_{2R_0}$ and $\|\nabla\eta_R\|_2$ bounded independently of $R$. Testing the equation with $\eta_R^2(\xi,C)$, we have
\begin{equation*}
\frac12\int_{\R^2}\eta_R^2(|\xi|^2+|C|^2)\dd x\leq\widetilde Q[\eta_R\xi,\eta_RC]=\int_{\R^2}|\nabla\eta_R|^2(|\xi|^2+|C|^2)\dd x.
\end{equation*}
Letting $R\to\infty$, we obtain $(\xi,C)\in L^2$.

\subsection{Angular momentum decomposition  }

Following \cite[Sections~3 and~4]{GS}, we complexify $\mathcal{X}$ via the real-linear isometry
\begin{equation*}
(\xi,C)\longmapsto\frac1{\sqrt2} (\xi,\bar\xi,C_1-iC_2,C_1+iC_2)    
\end{equation*}

Let $\mathbb{L}_\C$ be the complexification of $\mathbb{L}$ on $\mathcal{X}_\C=L^2(\R^2;\C^4)$. For $m\in\mathbb{Z}$, set 
$\mathcal{H}_{\rm rad}=L^2((0,\infty),r\dd r;\C^4)$
For $u\in\mathcal{H}_{\rm rad}$, define
\begin{equation}\label{eq:sector}
 J_m u=\frac1{\sqrt{2\pi}}
 \begin{pmatrix}
 u_1(r)e^{i(m+2)\theta}\\
 u_2(r)e^{i(m-2)\theta}\\
 -iu_3(r)e^{i(m-1)\theta}\\
 iu_4(r)e^{i(m+1)\theta}
 \end{pmatrix}.
\end{equation}

By the rotational symmetry of the standard vortex up to gauge transformations, we have the angular momentum decomposition
$\mathcal{X}_\C=\bigoplus_{m\in\mathbb{Z}}\mathcal{H}_m,$
where $\mathcal{H}_m=J_m\mathcal{H}_{\rm rad}$ is invariant under $\mathbb{L}_\C$. We define the radial operator $\widehat{\mathbb{L}}_m$ by
$\mathbb{L}_\C(J_m u)=J_m(\widehat{\mathbb{L}}_m u).$
Then the quadratic form of $\widehat{\mathbb{L}}_m$ is defined on $\widehat{\mathcal{D}}_m=J_m^{-1}H^1(\R^2;\C^4)$. More precisely, we have
\begin{equation*}
\widehat{\mathcal{D}}_m= \left\{u\in H^1_{\rm loc}((0,\infty);\C^4): \sum_{j=1}^4\int_0^\infty \left(|u_j'|^2+|u_j|^2+ \frac{\ell_{m,j}^2}{r^2}|u_j|^2\right)r\dd r<\infty \right\},
\end{equation*}
where $\ell_m=(m+2,m-2,m-1,m+1)$.  By logarithmic cutoffs at zero, we see that $C_c^\infty((0,\infty);\C^4)$ is dense in $\widehat{\mathcal{D}}_m$.

Let $\Delta_r:=\partial_r^2+r^{-1}\partial_r$ act on each component. By \eqref{eq:fixed-form} and \eqref{eq:sector}, we can write $\widehat{\mathbb{L}}_m$ as 
\begin{equation}\label{eq:unrotated}
\widehat{\mathbb{L}}_m=-\Delta_r+ \frac1{r^2}\diag\bigl((m+2(1-V))^2,(m-2(1-V))^2, (m-1)^2,(m+1)^2\bigr)+\mathcal{V}_0,
\end{equation}
where
\begin{equation}\label{eq:V0}
 \mathcal{V}_0=\begin{pmatrix}
 (\lambda+\tfrac12)U^2-\tfrac\lambda2 &\tfrac{\lambda-1}{2}U^2&U'-\frac{2(1-V)U}{r}&-U'-\frac{2(1-V)U}{r}\\
 \tfrac{\lambda-1}{2}U^2 &(\lambda+\tfrac12)U^2-\tfrac\lambda2&-U'-\frac{2(1-V)U}{r}&U'-\frac{2(1-V)U}{r}\\
 U'-\frac{2(1-V)U}{r}&-U'-\frac{2(1-V)U}{r}&U^2&0\\
 -U'-\frac{2(1-V)U}{r}&U'-\frac{2(1-V)U}{r}&0&U^2
 \end{pmatrix}.
\end{equation}

As in \cite{GS}, consider the orthogonal transformation $y=\mathcal{R}u$ with
\begin{equation*}
 \mathcal{R}=\frac1{\sqrt2}
 \begin{pmatrix}
 1&1&0&0\\
 -1&1&0&0\\
 0&0&1&1\\
 0&0&1&-1
 \end{pmatrix}.
\end{equation*}
Then we have
$\mathbb{L}_m=\mathcal{R}\widehat{\mathbb{L}}_m\mathcal{R}^T =-\Delta_r+W_m,$
where
\begin{equation*}
 W_m=\begin{pmatrix}
 \frac{m^2+4(1-V)^2}{r^2}+\frac\lambda2(3U^2-1) &-\frac{4m(1-V)}{r^2}&-\frac{4(1-V)U}{r}&0\\
 -\frac{4m(1-V)}{r^2} &\frac{m^2+4(1-V)^2}{r^2}+(\frac\lambda2+1)U^2-\frac\lambda2&0&-2U'\\
 -\frac{4(1-V)U}{r}&0&\frac{m^2+1}{r^2}+U^2&-\frac{2m}{r^2}\\
 0&-2U'&-\frac{2m}{r^2}&\frac{m^2+1}{r^2}+U^2
 \end{pmatrix}.
\end{equation*}
Note that all nonzero off-diagonal entries of $W_m$ are negative for $m\geq1$.

Let $\widehat Q_m$ and $Q_m$ be the quadratic forms of $\widehat{\mathbb{L}}_m$ and $\mathbb{L}_m$, respectively. Then $\mathcal{D}_m=\mathcal{R}\widehat{\mathcal{D}}_m$ and $Q_m[\mathcal{R}u]=\widehat Q_m[u]$. Moreover, we see that
$W_m\to\diag(\lambda,1,1,1),$
as $r\to\infty$, which implies that $\sigma_{\rm ess}(\mathbb{L}_m)=[1,\infty)$.

Thus, we can decompose  $\mathbb{L}_\C$ in terms of 
$\mathbb{L}_\C\simeq\bigoplus_{m\in\mathbb{Z}}\mathbb{L}_m$

By the reality condition $u^{(-m)}=(\bar u^{(m)}_2,\bar u^{(m)}_1, \bar u^{(m)}_4,\bar u^{(m)}_3)$, the operators $\mathbb{L}_m$ and $\mathbb{L}_{-m}$ have the same spectrum. Hence
\begin{equation}\label{eq:real-count}
\begin{aligned}
\ind_{\R}\mathbb{L}= &\ind_{\C}\mathbb{L}_0+2\sum_{m\geq1}\ind_{\C}\mathbb{L}_m,\\
\dim_{\R}\ker\mathbb{L}= &\dim_{\C}\ker\mathbb{L}_0+2\sum_{m\geq1}\dim_{\C}\ker\mathbb{L}_m.
\end{aligned}
\end{equation}

The following proposition reduces the proof of Theorem~\ref{thm:main} to the study of $\mathbb{L}_2$. 
\begin{proposition}\label{prop:modes}
For $\lambda>1$ and $m\geq0$ with $m\neq2$, we have $\mathbb{L}_m\geq0$ and $\mathbb{L}_m>0$ unless $m=1$. Moreover, we have
\begin{equation*}
\ker\mathbb{L}_1=\C(U',\frac{2(1-V)U}{r},\frac{2V'}{r},\frac{2V'}{r})^T
\end{equation*}
and $\ind_{\C}\mathbb{L}_2\geq1$.
\end{proposition}

\begin{proof}
For $m=0$, the only nonzero off-diagonal entries of $W_0$ are $(W_0)_{13}=(W_0)_{31}$ and $(W_0)_{24}=(W_0)_{42}$. Hence $\mathbb{L}_0$ preserves the two subspaces consisting of functions of the form $(y_1,0,y_3,0)^T$ and $(0,y_2,0,y_4)^T$, respectively. By \cite[Proposition~7]{GS}, the restrictions of $\mathbb{L}_0$ to both subspaces are strictly positive. Hence $\mathbb{L}_0>0$. 

For $m=1$, recall that the translational kernel $T_1+iT_2$ corresponds to
\begin{equation*}
\phi=\left(U',\frac{2(1-V)U}{r},\frac{2V'}{r},\frac{2V'}{r}\right)^T.
\end{equation*}
Since $\phi>0$ and $\mathbb{L}_1\phi=0$, by integrating by parts, we have
\begin{equation*}
Q_1[u]=\sum_{i=1}^4\int_0^\infty\phi_i^2\left|\left(\frac{u_i}{\phi_i}\right)'\right|^2r\dd r-\sum_{i<j}\int_0^\infty(W_1)_{ij}\phi_i\phi_j\left|\frac{u_i}{\phi_i}-\frac{u_j}{\phi_j}\right|^2r\dd r\geq0
\end{equation*}
for any $u\in C_c^\infty((0,+\infty);\C^4)$, where we have used the fact that $(W_1)_{ij}\leq0$ for $i\neq j$. By density, we have $\mathbb{L}_1\geq0$.

Let $u\in\mathcal{D}_1$ with $Q_1[u]=0$. Take $u^{(k)}\in C_c^\infty((0,+\infty);\C^4)$ such that $u^{(k)}\to u$ in $\mathcal{D}_1$. Then $Q_1[u^{(k)}]\to0$. For any $0<a<b<+\infty$, since $\phi_i>0$ on $[a,b]$, we have
$\frac{u_i^{(k)}}{\phi_i}\to\frac{u_i}{\phi_i}$ in $H^1((a,b))\quad\text{for }i=1,\dots,4.$
Since the integrands above are nonnegative, restricting the integrals to $(a,b)$ and passing to the limit as $k\to\infty$, we obtain
\begin{equation*}
\begin{aligned}
&\sum_{i=1}^4\int_a^b\phi_i^2\left|\left(\frac{u_i}{\phi_i}\right)'\right|^2r\dd r-\sum_{i<j}\int_a^b(W_1)_{ij}\phi_i\phi_j\left|\frac{u_i}{\phi_i}-\frac{u_j}{\phi_j}\right|^2r\dd r\\
\leq &\lim_{k\to\infty}Q_1[u^{(k)}]=0.
\end{aligned}
\end{equation*}
Since $a,b$ are arbitrary, we have $u_i=c_i\phi_i$ for some constants $c_i\in\C$. Since $(W_1)_{12}$, $(W_1)_{13}$ and $(W_1)_{24}$ are strictly negative, the estimate above gives $c_1=c_2=c_3=c_4$. Hence $\ker\mathbb{L}_1=\C\phi$.

For $m\geq3$, by \eqref{eq:unrotated}, we have
\begin{equation*}
\widehat{\mathbb{L}}_m-\widehat{\mathbb{L}}_1=\frac{m-1}{r^2}\diag(m+1+4(1-V),m+1-4(1-V),m-1,m+3).
\end{equation*}
Since $m+1-4(1-V)\geq4V>0$, the matrix on the right-hand side is positive definite. Recall that $\widehat{\mathcal{D}}_m\subset\widehat{\mathcal{D}}_1$ and $\widehat{\mathbb{L}}_1\geq0$. Hence the quadratic form of $\widehat{\mathbb{L}}_m$ is strictly positive for any nonzero $u\in\widehat{\mathcal{D}}_m$. Together with $\sigma_{\rm ess}(\mathbb{L}_m)=[1,+\infty)$, this yields $\mathbb{L}_m>0$.

For $m=2$, let $\chi$ be the positive solution of
\begin{equation*}
-\chi''-\frac{\chi'}r+\left(\frac4{r^2}+U^2\right)\chi=0
\end{equation*}
with $\chi(r)\sim r^{-2}$ as $r\to0$ and $\chi(r)\to0$ as $r\to\infty$. As in \cite[Section~7]{GS}, we take
\begin{equation*}
v=\left(\frac{rU'}{2(1-V)}\chi,U\chi,-\chi'-\frac{2\chi}{r},-\chi'-\frac{2\chi}{r}\right)^T\in\mathcal{D}_2.
\end{equation*}
By \cite[Equation~(40), Proposition~10 and Lemma~1]{GS} and \eqref{eq:profile-properties}, we have
\begin{equation*}
Q_2[v]\leq-3\int_0^\infty\left(U^2-\frac{r^2(U')^2}{4(1-V)^2}\right)\chi^2\frac{\dd r}{r}<0.
\end{equation*}
Hence $\ind_{\C}\mathbb{L}_2\geq1$.
\end{proof}

\section{Proof of Theorem~\ref{thm:main}}\label{sec:proof}

In this section, we give the proof of Theorem~\ref{thm:main}. By Proposition~\ref{prop:modes}, it suffices to prove \eqref{eq:upper-intro}.

The terms involving $U'$ in \eqref{eq:V0} make it difficult to estimate $\widehat Q_2$ directly. In view of the gauge invariance of $Q$, we introduce the following variables and reduce the problem to the estimate of a scalar quadratic form.

Recall that $\psi=Ue^{2i\theta}$ and $U>0$ on $(0,+\infty)$. For $(\xi,C)\in C_c^\infty(\R^2\setminus\{0\};\C\oplus\R^2)$, let
$p=\Rea\frac{\xi}{\psi}$ and $\chi=\Ima\frac{\xi}{\psi}.$
Since
$(\xi,C)-\Theta\chi=(\psi p,C-d\chi),$
by $\mathcal{L}\Theta=0$, we have $Q[\xi,C]=Q[\psi p,C-d\chi]$. Let $b=C-d\chi$. 

By \eqref{eq:radial} and integration by parts, we have
\begin{equation*}
\int_{\R^2}\left(|d(Up)|^2+\left(\frac{4(1-V)^2}{r^2}-\frac\lambda2(1-U^2)\right)U^2p^2\right)\dd x=\int_{\R^2}U^2|dp|^2\dd x.
\end{equation*}
Combining it with $|\nabla_A(Fe^{i\varphi})|^2=|dF|^2+F^2|d\varphi-A|^2$, we obtain
\begin{equation}\label{eq:relative-form}
Q[\psi p,b]=\int_{\R^2}\left(U^2|dp|^2+\lambda U^4p^2+U^2|b|^2-8(1-V)U^2p\langle b,d\theta\rangle+|db|^2\right)\dd x.
\end{equation}

We now extend the change of variables complex-linearly. For $u\in C_c^\infty((0,+\infty);\C^4)$, let $(\xi,C)$ denote the corresponding complexified perturbation given by $J_2u$. By \eqref{eq:sector}, we have
\begin{equation}\label{eq:relative-coordinates}
\begin{pmatrix}
p\\
\chi\\
C_r\\
C_\theta
\end{pmatrix}
=\frac{e^{2i\theta}}{\sqrt{2\pi}}
\begin{pmatrix}
\frac{u_1+u_2}{\sqrt2 U}\\
\frac{u_1-u_2}{i\sqrt2 U}\\
\frac{i(u_4-u_3)}{\sqrt2}\\
\frac{u_3+u_4}{\sqrt2}
\end{pmatrix},
\end{equation}
where $C=C_r\,dr+rC_\theta\,d\theta$. For notational simplicity, in what follows, we use the same notation for the radial parts of these functions. Similarly, writing $b=b_r\,dr+rb_\theta\,d\theta$, we have $b_r=C_r-\chi'$ and $b_\theta=C_\theta-2i\chi/r$ for the radial parts. Let $w=\frac{rb_\theta}{2}=\frac{rC_\theta}{2}-i\chi$.

Let $h=\frac{p+w}{\sqrt2}$, $\ell=\frac{p-w}{\sqrt2}$ and $X=\frac{\lambda r^2}{2}$. We define the scalar quadratic form
\begin{equation*}
\mathfrak{q}[h]=\int_0^\infty U^2(k|rh'|^2+\mathcal{V}|h|^2)\frac{\dd r}{r},
\end{equation*}
where $k=\frac8{8+r^2U^2}$ and
\begin{equation*}
\mathcal{V}=8V-4+\frac{(12-8V)XU^2}{12-8V+XU^2}.
\end{equation*}

To prove \eqref{eq:upper-intro}, it suffices to show that $\widehat Q_2[u]>0$ for any nonzero $u\in\widehat{\mathcal{D}}_2$ satisfying \eqref{eq:trace-condition}. We first establish the following relation between $\widehat Q_2$ and $\mathfrak{q}$.
\begin{lemma}\label{lem:scalar-reduction}
For any $u\in C_c^\infty((0,+\infty);\C^4)$, we have
\begin{equation*}
\begin{aligned}
\widehat Q_2[u]\geq &\mathfrak{q}[h]+\int_0^\infty(4+r^2U^2)\left|b_r+\frac{4iw'}{4+r^2U^2}\right|^2\frac{\dd r}{r}\\
&+\int_0^\infty U^2(12-8V+XU^2)\left|\ell+\frac{XU^2h}{12-8V+XU^2}\right|^2\frac{\dd r}{r}+\|\Theta^*(\xi,C)\|_2^2.
\end{aligned}
\end{equation*}
\end{lemma}

\begin{proof}
Since $rb_\theta=2w$, the radial coefficient of $*db$ in the second Fourier mode is $\frac{2(w'-ib_r)}{r}$. By completing the square, we have
\begin{equation*}
r^2U^2|b_r|^2+4|w'-ib_r|^2=(4+r^2U^2)\left|b_r+\frac{4iw'}{4+r^2U^2}\right|^2+\frac{4U^2|rw'|^2}{4+r^2U^2}.
\end{equation*}
By this identity and the Hermitian form corresponding to \eqref{eq:relative-form}, we obtain
\begin{equation}\label{eq:relative-squares}
\widehat Q_2[u]=I_2[p,w]+\int_0^\infty(4+r^2U^2)\left|b_r+\frac{4iw'}{4+r^2U^2}\right|^2\frac{\dd r}{r}+\|\Theta^*(\xi,C)\|_2^2,
\end{equation}
where
\begin{equation}\label{eq:relative-I2}
I_2[p,w]=\int_0^\infty U^2\left(|rp'|^2+\frac{4|rw'|^2}{4+r^2U^2}+(4+\lambda r^2U^2)|p|^2+4|w|^2-16(1-V)\Rea(p\bar w)\right)\frac{\dd r}{r}.
\end{equation}

By the definitions of $h$ and $\ell$, we have
\begin{equation*}
\begin{aligned}
&(4+\lambda r^2U^2)|p|^2+4|w|^2-16(1-V)\Rea(p\bar w)\\
= &(8V-4)|h|^2+(12-8V)|\ell|^2+XU^2|h+\ell|^2\\
= &\mathcal{V}|h|^2+(12-8V+XU^2)\left|\ell+\frac{XU^2h}{12-8V+XU^2}\right|^2.
\end{aligned}
\end{equation*}
Note that
\begin{equation}\label{eq:scalar-coefficients}
\mathcal{V}=\frac{8(XU^2+2-8(1-V)^2)}{12-8V+XU^2}.
\end{equation}
By the Cauchy-Schwarz inequality, we have
$|p'|^2+\frac{4}{4+r^2U^2}|w'|^2\geq k|h'|^2.$
It follows that
\begin{equation}\label{eq:scalar-reduction}
I_2[p,w]\geq\mathfrak{q}[h]+\int_0^\infty U^2(12-8V+XU^2)\left|\ell+\frac{XU^2h}{12-8V+XU^2}\right|^2\frac{\dd r}{r}.
\end{equation}
Combining \eqref{eq:relative-squares} and \eqref{eq:scalar-reduction}, we complete the proof.
\end{proof}

By \eqref{eq:relative-coordinates} and the definitions of $w$ and $h$, we have
\begin{equation*}
h(r)=\frac{u_2(r)}{U(r)}+\frac r4(u_3(r)+u_4(r)).
\end{equation*}

Let $\mathcal{T}(u)=h(r_c)$, where $r_c=\sqrt{\frac{8}{\lambda+1}}$ as in \eqref{eq:trace-condition}. By the definition of $h$, we have
\begin{equation*}
\mathcal{T}(u)=\frac{u_2(r_c)}{U(r_c)}+\frac{r_c}{4}(u_3(r_c)+u_4(r_c)).
\end{equation*}

For any $u\in\widehat{\mathcal{D}}_2$, by the definition of $J_2$, we have
\begin{equation*}
\sum_{j=1}^4\int_{r_c/2}^{2r_c}(|u_j'|^2+|u_j|^2)\dd r\leq\frac{2}{r_c}\|J_2u\|_{H^1(\R^2;\C^4)}^2.
\end{equation*}

Since $U(r_c)>0$, by Sobolev inequality, we have
\begin{equation*}
|\mathcal{T}(u)|\leq C\sum_{j=2}^4\|u_j\|_{H^1((r_c/2,2r_c))}\leq C\|J_2u\|_{H^1(\R^2;\C^4)}.
\end{equation*}
Hence $\mathcal{T}$ is a continuous complex linear functional on $\widehat{\mathcal{D}}_2$.

Let $\eta\in C_c^\infty((0,+\infty))$ with $\eta(r_c)=1$ and set $u_*=(0,U\eta,0,0)^T$. Then $\mathcal{T}(u_*)=1$. For any $u\in\widehat{\mathcal{D}}_2$, we have
$u=(u-\mathcal{T}(u)u_*)+\mathcal{T}(u)u_*.$
Since $u-\mathcal{T}(u)u_*\in\ker\mathcal{T}$ and $\mathcal{T}(u_*)=1$, we have $\widehat{\mathcal{D}}_2=\ker\mathcal{T}\oplus\C u_*$. Hence $\ker\mathcal{T}$ is of complex codimension one in $\widehat{\mathcal{D}}_2$.

By Lemma~\ref{lem:scalar-reduction}, we next need to estimate $\mathfrak{q}[h]$ for $h$ satisfying $h(r_c)=0$.

\begin{proposition}\label{prop:scalar-positive}
For $h\in C_c^\infty((0,+\infty);\C)$ with $h(r_c)=0$, we have
\begin{equation}\label{eq:positive}
\mathfrak{q}[h]\geq\frac{\lambda^2(\lambda+4)}{3(\lambda+1)^4}\int_0^{r_c}k|(Uh)'|^2r\dd r+\left(\frac32\log3-\frac43\right)\int_{r_c}^\infty U^2k|h'|^2r\dd r.
\end{equation}
In particular, $\mathfrak{q}[h]>0$ if $h\neq0$.
\end{proposition}

\begin{proof}
To prove the positivity of $\mathfrak{q}[h]$, we need to control the integral of $\frac{U^2\mathcal{V}|h|^2}{r}$ on the set where $\mathcal{V}<0$. We first determine the sign of $\mathcal{V}$. By \eqref{eq:scalar-coefficients}, we have
\begin{equation*}
\mathcal{V}=\frac{8(\lambda r^2U^2+4-16(1-V)^2)}{\lambda r^2U^2+24-16V}.
\end{equation*}
Since $0<U,V<1$ and $U',V'>0$, the denominator is positive and the numerator is strictly increasing. Moreover, $\mathcal{V}\to-4$ as $r\to0$ and $\mathcal{V}\to8$ as $r\to\infty$. Hence there exists a unique $r_*>0$ such that $\mathcal{V}<0$ on $(0,r_*)$ and $\mathcal{V}>0$ on $(r_*,+\infty)$. 

By Lemma~\ref{lem:potential-bounds}, we have
\begin{equation}\label{eq:outer-potential}
\mathcal{V}_-(r)\leq2\left(3-\frac{r^2}{r_c^2}\right)_+,
\end{equation}
where $\mathcal{V}_- =\max\{-\mathcal{V},0\}$. In particular, $r_*\leq\sqrt3r_c$. Since $h(r_c)=0$, we will estimate $\mathfrak{q}[h]$ on $(0,r_c)$ and $(r_c,+\infty)$ separately.

We first estimate the integral over $(0,r_c)$. By integration by parts, we have
\begin{equation*}
\int_0^{r_c}U^2(k|rh'|^2+\mathcal{V}|h|^2)\frac{\dd r}{r}=\int_0^{r_c}\left(k|r(Uh)'|^2+\widehat{\mathcal{V}}|Uh|^2\right)\frac{\dd r}{r},
\end{equation*}
where by \eqref{eq:radial},
\begin{equation}\label{eq:interior-potential}
\widehat{\mathcal{V}}:=\mathcal{V}+\frac{r(rkU')'}{U}=\mathcal{V}+k\big(4(1-V)^2-X(1-U^2)\big)+rk'\frac{rU'}U.
\end{equation}

Since $\mathcal{V}=8V-4+O(r^6)$ and $k-1,rk'=O(r^6)$ as $r\to0$, we have
\begin{equation*}
\widehat{\mathcal{V}}=4V^2-X+O(r^6)=-\frac{\lambda r^2}{2}+O(r^4).
\end{equation*}

By Lemma~\ref{lem:potential-bounds}, $\widehat{\mathcal{V}}_-\leq\frac{\lambda r^2}{2}+\frac{r^4}{4}$ and $k^{-1}\leq1+\lambda r^4/32$ on $(0,r_c)$. 

Using Cauchy-Schwarz inequality, we have
\begin{equation*}
|U(r)h(r)|^2\leq\left(\int_r^{r_c}\frac{\dd t}{tk(t)}\right)\int_0^{r_c}k|(Uh)'|^2t\dd t
\end{equation*}
for $0<r<r_c$. It follows that
\begin{equation*}
\int_0^{r_c}\widehat{\mathcal{V}}_-|Uh|^2\frac{\dd r}{r}\leq M_{\rm in}\int_0^{r_c}k|(Uh)'|^2r\dd r,
\end{equation*}
where
\begin{equation*}
\begin{aligned}
&M_{\rm in}=\int_0^{r_c}\widehat{\mathcal{V}}_-(r)\left(\int_r^{r_c}\frac{\dd t}{tk(t)}\right)\frac{\dd r}{r}\\
\leq &\int_0^{r_c}\left(\frac{\lambda r^2}{2}+\frac{r^4}{4}\right)\left(\log\frac{r_c}{r}+\frac{\lambda}{128}(r_c^4-r^4)\right)\frac{\dd r}{r}=1-\frac{\lambda^2(\lambda+4)}{3(\lambda+1)^4}.
\end{aligned}
\end{equation*}
Hence,
\begin{equation*}
\int_0^{r_c}U^2(k|rh'|^2+\mathcal{V}|h|^2)\frac{\dd r}{r}\geq(1-M_{\rm in})\int_0^{r_c}k|(Uh)'|^2r\dd r\geq0.
\end{equation*}

Next we estimate the integral over $(r_c,+\infty)$. Using Cauchy-Schwarz inequality, we have
\begin{equation*}
|h(r)|^2\leq\left(\int_{r_c}^r\frac{\dd t}{tU(t)^2k(t)}\right)\int_{r_c}^\infty U^2k|h'|^2t\dd t
\end{equation*}
for $r>r_c$. 

By \eqref{eq:profile-properties}, we have $U'/U\leq2/r$ and hence 
$\frac{U(r)^2}{U(t)^2}\leq\left(\frac{r}{t}\right)^4$
for $r_c\leq t\leq r$. Let $\rho=\frac{r^2}{r_c^2}$. By the definition of $k$ and $r_c^2\leq4$, we obtain
\begin{equation*}
U(r)^2\int_{r_c}^r\frac{\dd t}{tU(t)^2k(t)}\leq\frac{\rho^2-1}{4}+\frac{U(r)^2r_c^2}{16}(\rho-1)\leq\frac{(\rho-1)(\rho+2)}4.
\end{equation*}
Since $\mathcal{V}\geq0$ for $r\geq\sqrt3r_c$, it follows from \eqref{eq:outer-potential} that
\begin{equation*}
\int_{r_c}^\infty U^2\mathcal{V}_-|h|^2\frac{\dd r}{r}\leq M_{\rm out}\int_{r_c}^\infty U^2k|h'|^2r\dd r,
\end{equation*}
where
\begin{equation*}
\begin{aligned}
&M_{\rm out}=\int_{r_c}^{\sqrt3r_c}U(r)^2\mathcal{V}_-(r)\left(\int_{r_c}^r\frac{\dd t}{tU(t)^2k(t)}\right)\frac{\dd r}{r}\\
\leq &\frac14\int_1^3(3-\rho)(\rho-1)\frac{\rho+2}{\rho}\dd\rho=\frac73-\frac32\log3<1.
\end{aligned}
\end{equation*}
Hence
\begin{equation*}
\int_{r_c}^\infty U^2(k|rh'|^2+\mathcal{V}|h|^2)\frac{\dd r}{r}\geq(1-M_{\rm out})\int_{r_c}^\infty U^2k|h'|^2r\dd r\geq0.
\end{equation*}
Combining the two estimates, we obtain \eqref{eq:positive}.
\end{proof}

The estimate of $M_{\rm out}$ also gives a positive supersolution of the scalar equation on $(r_c,+\infty)$. Let
\begin{equation*}
S_{\rm out}(r)=1-\int_r^\infty\frac{1}{tU(t)^2k(t)}\left(\int_t^\infty\frac{U(\tau)^2\mathcal{V}_-(\tau)}{\tau}\dd\tau\right)\dd t.
\end{equation*}
It follows that $S_{\rm out}(r_c)=1-M_{\rm out}$. 

Since $S_{\rm out}'\geq0$, we have $0<1-M_{\rm out}\leq S_{\rm out}\leq1$. Moreover,
\begin{equation*}
-(rU^2k S_{\rm out}')'+\frac{U^2\mathcal{V}}{r}S_{\rm out}=\frac{U^2}{r}(\mathcal{V}_-+\mathcal{V}S_{\rm out})\geq0.
\end{equation*}

With the preparation above, we will give the proof of Theorem~\ref{thm:main}.
\begin{proof}[Proof of Theorem~\ref{thm:main}]
By Lemma~\ref{lem:scalar-reduction} and Proposition~\ref{prop:scalar-positive}, we have
$\widehat Q_2[u]\geq0$
for any $u\in C_c^\infty((0,+\infty);\C^4)$ with $\mathcal{T}(u)=0$. We will show that $\widehat Q_2[u]>0$ for any $0\neq u\in\ker\mathcal{T}\subset\widehat{\mathcal{D}}_2$.

Let $u\in\widehat{\mathcal{D}}_2$ with $\mathcal{T}(u)=0$. By density, there exists a sequence $u_j\in C_c^\infty((0,+\infty);\C^4)$ such that $u_j\to u$ in $\widehat{\mathcal{D}}_2$. Recall that $\mathcal{T}$ is continuous on $\widehat{\mathcal{D}}_2$ and $\mathcal{T}(u_*)=1$. Hence $\mathcal{T}(u_j)\to0$ and
$u_j-\mathcal{T}(u_j)u_*\to u$ in $\widehat{\mathcal{D}}_2.$
Since $\mathcal{T}(u_j-\mathcal{T}(u_j)u_*)=0$, without loss of generality, we assume that $\mathcal{T}(u_j)=0$.

By the definition of $\widehat{\mathcal{D}}_2$, we have $J_2u_j\to J_2u$ in $H^1(\R^2;\C^4)$ and hence
$\widehat Q_2[u_j]\to\widehat Q_2[u].$
Moreover, for any $0<a<b<+\infty$, we have
$u_j\to u$ in $H^1((a,b);\C^4).$

Let $h_j,w_j,\ell_j$ and $b_{r,j}$ be the functions corresponding to $u_j$. Since $U>0$ on $(0,+\infty)$, by the definitions of these functions, we have
$h_j\to h,\quad w_j\to w,\quad\ell_j\to\ell$ in $H^1_{\rm loc}((0,+\infty))$
and $b_{r,j}\to b_r$ in $L^2_{\rm loc}((0,+\infty))$. Let $(\xi_j,C_j)$ and $(\xi,C)$ denote the perturbations in the complexified space corresponding to $J_2u_j$ and $J_2u$, respectively. By the definition of $\Theta^*$, we also have
$\Theta^*(\xi_j,C_j)\to\Theta^*(\xi,C)$ in $L^2.$

By Lemma~\ref{lem:scalar-reduction} and \eqref{eq:positive}, we obtain a lower bound for $\widehat Q_2[u_j]$ consisting of nonnegative terms. For any $0<a<r_c<b<+\infty$, we restrict the radial integrals in this lower bound to $(a,b)$. By the above convergence, we can pass to the limit as $j\to\infty$ in these integrals. Letting $a\to0$ and $b\to+\infty$, by the monotone convergence theorem, we obtain
\begin{equation*}
\begin{aligned}
\widehat Q_2[u]\geq &\frac{\lambda^2(\lambda+4)}{3(\lambda+1)^4}\int_0^{r_c}k|(Uh)'|^2r\dd r+\left(\frac32\log3-\frac43\right)\int_{r_c}^\infty U^2k|h'|^2r\dd r\\
&+\int_0^\infty(4+r^2U^2)\left|b_r+\frac{4iw'}{4+r^2U^2}\right|^2\frac{\dd r}{r}\\
&+\int_0^\infty U^2(12-8V+XU^2)\left|\ell+\frac{XU^2h}{12-8V+XU^2}\right|^2\frac{\dd r}{r}+\|\Theta^*(\xi,C)\|_2^2.
\end{aligned}
\end{equation*}
In particular, $\widehat Q_2[u]\geq0$.

Now assume that $\widehat Q_2[u]=0$. Since $\lambda>1$, $0<U,V<1$ and $k>0$ on $(0,+\infty)$, by the inequality above, we have
$(Uh)'=0$ on $(0,r_c)$
and $h'=0$ on $(r_c,+\infty)$. Recall that $h\in H^1_{\rm loc}((0,+\infty))$ and $h(r_c)=\mathcal{T}(u)=0$. Hence $Uh=0$ on $(0,r_c)$ and $h=0$ on $(r_c,+\infty)$. Since $U>0$, we have $h=0$ on $(0,+\infty)$.

It follows from the above inequality that
$\ell+\frac{XU^2h}{12-8V+XU^2}=0.$
Hence $\ell=0$. By the definitions of $h$ and $\ell$, we have $p=w=0$. Moreover,
$b_r+\frac{4iw'}{4+r^2U^2}=0,$
which implies that $b_r=0$. Since $b_\theta=\frac{2w}{r}$, we also have $b_\theta=0$ and hence $b=0$.

Recall that $p=w=0$ and $b=0$. By the definitions of $p,\chi$ and $b$, we have
$(\xi,C)=\Theta\gamma=(i\gamma\psi,d\gamma),$
where $\gamma=\frac{e^{2i\theta}\chi(r)}{\sqrt{2\pi}}$. Since $(\xi,C)\in L^2$, we have
\begin{equation*}
\int_0^\infty\left(U^2|\chi|^2+|\chi'|^2+\frac{4|\chi|^2}{r^2}\right)r\dd r<+\infty.
\end{equation*}
Since $\frac{\chi}{r}\in L^2((0,+\infty);r\dd r)$, we have $\int_0^1|\chi|^2r\dd r<+\infty$. 

On the other hand, since $U\to1$ as $r\to\infty$, we have $\int_1^\infty|\chi|^2r\dd r<+\infty$. Consequently,
\begin{equation*}
\int_0^\infty\left(|\chi|^2+|\chi'|^2+\frac{4|\chi|^2}{r^2}\right)r\dd r<+\infty,
\end{equation*}
which implies that $\gamma\in H^1(\R^2;\C)$.

By the estimate of $\widehat Q_2[u]$, we have $\Theta^*(\xi,C)=0$. Thus
$\Theta^*\Theta\gamma=-\Delta\gamma+U^2\gamma=0$ in $\R^2.$
Multiplying the equation by $\bar\gamma$ and integrating by parts, we have
\begin{equation*}
\int_{\R^2}(|d\gamma|^2+U^2|\gamma|^2)\dd x=0.
\end{equation*}
Hence $\gamma=0$ and $(\xi,C)=0$, which implies that $u=0$. Therefore, we have proved that
\begin{equation*}
\widehat Q_2[u]>0\quad\text{for all }u\in\ker\mathcal{T}\setminus\{0\}.
\end{equation*}

Suppose that $\ind_{\C}\widehat{\mathbb{L}}_2+\dim_{\C}\ker\widehat{\mathbb{L}}_2\geq2$. Then there exist two orthonormal eigenfunctions $u^{(1)},u^{(2)}$ of $\widehat{\mathbb{L}}_2$ corresponding to eigenvalues $\mu_1,\mu_2\leq0$, respectively. Since $\ker\mathcal{T}$ is of complex codimension one, there exist constants $c_1,c_2\in\C$ with $|c_1|^2+|c_2|^2=1$ such that
$\mathcal{T}(c_1u^{(1)}+c_2u^{(2)})=0.$
However, we have
\begin{equation*}
\widehat Q_2[c_1u^{(1)}+c_2u^{(2)}]=\mu_1|c_1|^2+\mu_2|c_2|^2\leq0,
\end{equation*}
which is a contradiction. Hence
\begin{equation*}
\ind_{\C}\mathbb{L}_2+\dim_{\C}\ker\mathbb{L}_2\leq1.
\end{equation*}
By Proposition~\ref{prop:modes}, $\ind_{\C}\mathbb{L}_2\geq1$. Therefore, $\ind_{\C}\mathbb{L}_2=1$ and $\ker\mathbb{L}_2=\{0\}$. By \eqref{eq:real-count} and Proposition~\ref{prop:modes}, we obtain $\ind_{\R}\mathbb{L}=2$ and
\begin{equation*}
\ker\mathbb{L}=\Span_{\R}\{T_1,T_2\}.
\end{equation*}
\end{proof}

\appendix
\section{Auxiliary estimates}\label{app:estimates}
Recall that $X=\frac{\lambda r^2}{2}$. We first give some estimates of $U$ and $V$ which will be used to estimate $\mathcal{V}_-$ and $\widehat{\mathcal{V}}_-$.

\begin{lemma}\label{lem:analytic-profiles}
For any $r>0$, we have
\begin{equation}\label{eq:analytic-magnetic-bounds}
\frac{r^2}{8}(1-U^2)\leq V\leq\frac{\sqrt{\lambda}r^2}{8}
\end{equation}
and
\begin{equation}\label{eq:analytic-Higgs-bounds}
\frac{3}{4}\left(1-\frac{4}{X}\right)\leq U^2\leq\frac{X}{2}.
\end{equation}
\end{lemma}

\begin{proof}
We first prove \eqref{eq:analytic-magnetic-bounds}. By \eqref{eq:radial}, we have
$\left(\frac{2V'}{r}\right)'=-\frac{2(1-V)U^2}{r}<0.$
Since $V'>0$ and $V$ is bounded, we have $\lim_{r\to\infty}\frac{2V'}{r}=0$. Moreover, by $U=O(r^2)$ as $r\to0$ and the above identity, $\lim_{r\to0}\frac{2V'}{r}$ exists and is finite.

By \eqref{eq:profile-properties}, we have
\begin{equation*}
\left(\frac{2V'}{r}-\frac{1-U^2}{2}\right)'=U\left(U'-\frac{2(1-V)U}{r}\right)<0.
\end{equation*}
Since $U\to1$ and $\frac{2V'}{r}\to0$ as $r\to\infty$, we have
$\frac{1-U^2}{2}\leq\frac{2V'}{r}\leq\lim_{t\to0}\frac{2V'(t)}{t}.$

By \eqref{eq:radial}, we also have (see \cite[Equation~(2.4)]{Murakami})
\begin{equation*}
\frac{\dd}{\dd r}\left(\frac{1}{2}(U')^2-\frac{2(1-V)^2U^2}{r^2}+\frac{2(V')^2}{r^2}-\frac{\lambda}{8}(1-U^2)^2\right)=\frac{4(1-V)^2U^2-r^2(U')^2}{r^3}>0.
\end{equation*}
By \eqref{eq:profile-properties}, $U'=O(r)$ as $r\to0$ and $U'\to0$ as $r\to\infty$. Taking $r\to0$, we obtain
\begin{equation*}
\frac{1}{2}\left(\lim_{r\to0}\frac{2V'}{r}\right)^2-\frac{\lambda}{8}\leq0.
\end{equation*}
Hence,
\begin{equation*}
\frac{1-U^2}{2}\leq\frac{2V'}{r}\leq\lim_{t\to0}\frac{2V'(t)}{t}\leq\frac{\sqrt{\lambda}}{2}.
\end{equation*}

Since $\frac{2V'}{r}$ is decreasing, we have
\begin{equation*}
\frac{r^2}{8}(1-U^2)\leq\frac{rV'}{2}\leq\int_0^r V'(t)\dd t=V(r)\leq\frac{\sqrt{\lambda}r^2}{8}.
\end{equation*}
This proves \eqref{eq:analytic-magnetic-bounds}.

Next we prove the upper bound for $U^2$ in \eqref{eq:analytic-Higgs-bounds}. Since $U^2<1$, it suffices to consider the case $X<2$. Let $g=\sqrt{\frac{X}{2}}$. By \eqref{eq:analytic-magnetic-bounds}, we have
$V\leq\frac{\sqrt{\lambda}r^2}{8}=\frac{X}{4\sqrt{\lambda}}\leq\frac{X}{4}.$
By \eqref{eq:radial}, on $\{U\geq g\}$ with $X<2$, we have
\begin{equation*}
\begin{aligned}
&\frac{r(rU')'}{U}-\frac{r(rg')'}{g}=4(1-V)^2-X(1-U^2)-1\\
\geq &4\left(1-\frac{X}{4}\right)^2-X\left(1-\frac{X}{2}\right)-1=\frac{3}{4}(X-2)^2>0.
\end{aligned}
\end{equation*}
Since $U=O(r^2)$ as $r\to0$, we have $\frac{U}{g}\to0$ as $r\to0$. When $X=2$, we have $g=1>U$. Suppose that $U>g$ somewhere with $X<2$. Then $\frac{U}{g}$ attains a maximum greater than $1$ at some point with $X<2$. At this point, we have
$\left(\frac{U}{g}\right)'=0$ and $\left(\frac{U}{g}\right)''\leq0.$
Hence
\begin{equation*}
\frac{r(rU')'}{U}-\frac{r(rg')'}{g}=\frac{r^2g}{U}\left(\frac{U}{g}\right)''\leq0,
\end{equation*}
which is a contradiction. Thus $U^2\leq\frac{X}{2}$.

To prove the lower bound for $U^2$, let $g=\frac{X}{\sqrt{X^2+4X+64}}$. We will show that $U\geq g$ on $(0,+\infty)$. By a direct calculation, we have
\begin{equation*}
\frac{r(rg')'}{g}-4+X(1-g^2)=\frac{40X((X-7)^2+15)}{(X^2+4X+64)^2}>0.
\end{equation*}
By \eqref{eq:radial}, on $\{U<g\}$, we have
\begin{equation*}
\frac{r(rU')'}{U}=4(1-V)^2-X(1-U^2)<4-X(1-g^2)<\frac{r(rg')'}{g}.
\end{equation*}
Multiplying the inequality by $\frac{Ug}{r}$, we obtain
\begin{equation*}
\left(rg^2\left(\frac{U}{g}\right)'\right)'=g(rU')'-U(rg')'<0.
\end{equation*}
Recall that $U\sim cr^2$ as $r\to0$. By the definition of $g$, we have $g\sim\frac{\lambda r^2}{16}$ as $r\to0$. Hence $\frac{U}{g}$ is bounded near zero. Since $U',g'=O(r)$ as $r\to0$, we have
\begin{equation*}
\lim_{r\to0}rg^2\left(\frac{U}{g}\right)'=\lim_{r\to0}r(gU'-Ug')=0.
\end{equation*}
Since $1-g\sim\frac{2}{X}$ and $1-U=O(e^{-\delta r})$ as $r\to\infty$, we have $U>g$ for sufficiently large $r$.

Suppose that $\{U<g\}\neq\emptyset$. Multiplying the above differential inequality by $\left(1-\frac{U}{g}\right)_+$ and integrating by parts, we have
\begin{equation*}
0\leq\int_{\{U<g\}}g^2\left|\left(\frac{U}{g}\right)'\right|^2r\dd r=\int_0^\infty\left(rg^2\left(\frac{U}{g}\right)'\right)'\left(1-\frac{U}{g}\right)_+\dd r<0,
\end{equation*}
which is a contradiction. Hence $U\geq g$ on $(0,+\infty)$ and
\begin{equation*}
4-X+\frac{4XU^2}{3}\geq4-X+\frac{4Xg^2}{3}=\frac{(X-7)^2(X+14)+3X+82}{3(X^2+4X+64)}>0.
\end{equation*}
Thus $U^2\geq\frac{3}{4}\left(1-\frac{4}{X}\right)$.
\end{proof}

By Lemma~\ref{lem:analytic-profiles}, we obtain the following estimates used in the proof of Proposition~\ref{prop:scalar-positive}.

\begin{lemma}\label{lem:potential-bounds}
Let $\mathcal{V}$ and $\widehat{\mathcal{V}}$ be given by \eqref{eq:scalar-coefficients} and \eqref{eq:interior-potential} respectively. For any $r>0$, we have
$\mathcal{V}_-(r)\leq2\left(3-\frac{r^2}{r_c^2}\right)_+.$
Moreover, on $(0,r_c)$, we have
$\widehat{\mathcal{V}}_-\leq\frac{\lambda r^2}{2}+\frac{r^4}{4}$
and
$k^{-1}\leq1+\frac{\lambda r^4}{32}.$
\end{lemma}

\begin{proof}
We first estimate $\mathcal{V}_-$. By \eqref{eq:scalar-coefficients}, on $\{\mathcal{V}<0\}$, we have
\begin{equation*}
XU^2<8(1-V)^2-2\leq\frac{12-8V}{2}\leq6.
\end{equation*}
Hence,
$\frac{12-8V}{12-8V+XU^2}\geq\frac{2}{3}.$
Moreover, by \eqref{eq:analytic-Higgs-bounds} and $U^2<1$, we have
\begin{equation*}
-2\leq-\frac{XU^2}{3}\leq X\left(1-\frac{4U^2}{3}\right)\leq4.
\end{equation*}

Since $\lambda>1$, we have
\begin{equation*}
\left(1-\frac{3}{\lambda}\right)X\left(1-\frac{4U^2}{3}\right)\leq4.
\end{equation*}
Thus by \eqref{eq:scalar-coefficients} and \eqref{eq:analytic-magnetic-bounds}, we have
\begin{equation*}
\begin{aligned}
-\mathcal{V}=&4-8V-\frac{(12-8V)XU^2}{12-8V+XU^2}\\
\leq &4-r^2(1-U^2)-\frac{2XU^2}{3}\\
= &4-\frac{(\lambda+1)r^2}{4}+\frac{1}{2}\left(1-\frac{3}{\lambda}\right)X\left(1-\frac{4U^2}{3}\right)\\
\leq &6-\frac{(\lambda+1)r^2}{4}=2\left(3-\frac{r^2}{r_c^2}\right).
\end{aligned}
\end{equation*}
Since $\mathcal{V}_-=0$ on $\{\mathcal{V}\geq0\}$, we obtain $\mathcal{V}_-(r)\leq2\left(3-\frac{r^2}{r_c^2}\right)_+$ for any $r>0$.

Next we estimate $\widehat{\mathcal{V}}_-$ on $(0,r_c)$. By \eqref{eq:analytic-magnetic-bounds} and the definition of $r_c$, we have
\begin{equation*}
V\leq\frac{\sqrt{\lambda}r^2}{8}\leq\frac{\sqrt{\lambda}}{\lambda+1}\leq\frac{1}{2}.
\end{equation*}
Recall that $k=\frac{8}{8+r^2U^2}$. By a direct calculation,
$rk'=-2k(1-k)\left(1+\frac{rU'}{U}\right).$

By \eqref{eq:profile-properties}, $0<\frac{rU'}{U}<2(1-V)\leq2$. Since $0<k<1$, we have
\begin{equation*}
-rk'\frac{rU'}{U}=2k(1-k)\left(1+\frac{rU'}{U}\right)\frac{rU'}{U}\leq12(1-k).
\end{equation*}

By \eqref{eq:scalar-coefficients} and \eqref{eq:interior-potential}, we have
\begin{equation*}
\begin{aligned}
-\widehat{\mathcal{V}}=&kX(1-U^2)-\frac{(12-8V)XU^2}{12-8V+XU^2}-4V^2+4(1-k)(1-V)^2-rk'\frac{rU'}{U}\\
\leq &kX(1-U^2)-\frac{(12-8V)XU^2}{12-8V+XU^2}+16(1-k).
\end{aligned}
\end{equation*}

Since $V\leq\frac{1}{2}$ on $(0,r_c)$, we have
\begin{equation*}
\frac{12-8V}{4\lambda}-1\geq\frac{2}{\lambda}-1\geq-\left(1-\frac{1}{\lambda}\right)^2.
\end{equation*}
Together with $k^{-1}=1+\frac{XU^2}{4\lambda}$, this gives
\begin{equation*}
\begin{aligned}
\frac{12-8V}{k(12-8V+XU^2)}=1+\left(\frac{12-8V}{4\lambda}-1\right)\frac{XU^2}{12-8V+XU^2}\geq 1-\left(1-\frac{1}{\lambda}\right)^2.
\end{aligned}
\end{equation*}

Since $1-k=\frac{kXU^2}{4\lambda}$, by the above estimates, we obtain
\begin{equation*}
\begin{aligned}
-\widehat{\mathcal{V}}\leq &kX\left(1+\left(\frac{4}{\lambda}-2+\left(1-\frac{1}{\lambda}\right)^2\right)U^2\right)\\
= &kX\left(1+\left(\frac{2}{\lambda^2}-\left(1-\frac{1}{\lambda}\right)^2\right)U^2\right)\leq kX\left(1+\frac{2U^2}{\lambda^2}\right).
\end{aligned}
\end{equation*}

By \eqref{eq:analytic-Higgs-bounds} and $k\leq1$, we have
\begin{equation*}
\widehat{\mathcal{V}}_-\leq X+\frac{X^2}{\lambda^2}=\frac{\lambda r^2}{2}+\frac{r^4}{4}.
\end{equation*}

Finally, by \eqref{eq:analytic-Higgs-bounds}, we obtain
$k^{-1}=1+\frac{r^2U^2}{8}\leq1+\frac{\lambda r^4}{32}.$
\end{proof}

\section*{Acknowledgements}
Juncheng Wei was supported by the National R\&D Program of China (Grant No.\ 2022YFA1005602) and the Hong Kong General Research Fund (No.\ 14303125) ``On Fujita equation in the critical or supercritical regime''.

\section*{Declaration of AI assistance}
Our initial approach dates back to September 2026, when we explored a trace condition on $u_2$ in discussions with ChatGPT (OpenAI) and tested various barrier functions through computer-assisted calculations. More recently, with the assistance of GPT-6.2 (OpenAI), we identified the gauge-invariant trace functional $\mathcal{T}$, which led to the purely analytic proof presented here. AI also assisted in the preparation of the manuscript. The authors take full responsibility for all mathematical results and proofs.

\end{document}